\documentclass{amsart}
\usepackage{amsthm,amsmath,amssymb,enumitem,mathtools,mathrsfs,fullpage,tikz,graphicx,url,atableau}
\usetikzlibrary{patterns}
\numberwithin{equation}{section}

\usepackage{comment}

\usepackage[sort]{natbib} 

\usepackage[normalem]{ulem}
\usepackage{xcolor}
\DeclareRobustCommand{\erase}{\bgroup\markoverwith{\textcolor{red}{\rule[.5ex]{2pt}{0.4pt}}}\ULon}

\theoremstyle{plain}
\newtheorem{thm}{Theorem}[section]
\newtheorem{cor}[thm]{Corollary}
\newtheorem{prop}[thm]{Proposition}

\newtheorem{lem}[thm]{Lemma}

\theoremstyle{definition}
\newtheorem{defn}[thm]{Definition}
\newtheorem{rmk}[thm]{Remark}
\newtheorem{example}[thm]{Example}

\DeclareMathOperator{\conv}{conv}

\DeclareMathOperator{\In}{In}
\DeclareMathOperator{\Out}{Out}
\DeclareMathOperator{\PS}{PS}

\DeclareMathOperator{\Rev}{Rev}

\DeclareMathOperator{\supp}{Supp}

\newcommand{\RR}{\mathbb{R}}
\newcommand{\ZZ}{\mathbb{Z}}

\newcommand{\calC}{\mathcal{C}}
\newcommand{\calF}{\mathcal{F}}

\newcommand{\calI}{\mathcal{I}}
\newcommand{\calL}{\mathcal{L}}

\newcommand{\calV}{\mathcal{V}}

\tikzset{
B/.style={fill=blue!20},
G/.style={fill=red!20},
}

\title{Vertices of preorder polytopes}

\author[Clarke]{Oliver Clarke}
\address{Department of Mathematical Sciences \\
         Durham University \\
\url{https://sites.google.com/view/oclarke-homepage/}}
\email{oliver.clarke@durham.ac.uk}

\author[Davis]{Robert Davis}
\address{Department of Mathematics\\
         Colgate University\\
\url{https://sites.google.com/view/rtda223/}}
\email{rdavis@colgate.edu}

\author[Higashitani]{Akihiro Higashitani}
\address{Department of Pure and Applied Mathematics \\
         Osaka University \\
\url{https://sv2-mat.ist.osaka-u.ac.jp/~higashitani/index.html}}
\email{higashitani@ist.osaka-u.ac.jp}

\date{\today}

\begin{document}

\begin{abstract}
    Preorder polytopes are a class of lattice polytopes recently introduced by Athanasiadis and Chapoton, building on Chapoton's study of arbor polytopes.
    Given a preorder $\tau$, the preorder polytope $Q_\tau$ is defined by a certain set of inequalities that are reminiscent of the chain polytope of a poset.
    Among many other results, Athanasiadis and Chapoton showed that $Q_\tau$ is a lattice generalized permutohedron, in fact expressing $Q_\tau$ as a Minkowski sum of certain lattice simplices.
    
    In this article, we specifically study the vertices of $Q_\tau$ via the ideals of $\tau$.
    Namely, we show that $Q_\tau$ is the intersection of Pitman-Stanley polytopes obtained from linear extensions of $\tau$.
    In fact, each vertex of $Q_\tau$ is a vertex of $Q_\Lambda$ where $\Lambda$ is a linear extension of $\tau$ that has had its ties broken.
    As an application, we compute an explicit formula for the number of vertices of $Q_\tau$ when $\tau$ is the poset $C_n \times C_2$, the product of an $n$-element chain and a $2$-element chain.  
    
    Along the way, we show that if $\tau$ induces a tree poset with a maximum element, then $Q_\tau$ is in fact (unimodularly equivalent to) a flow polytope.
    These polytopes have well-known descriptions of their vertices. 
    Moreover, these preorder polytopes are combinatorial cubes that are, in general, distinct from Pitman-Stanley polytopes.
\end{abstract}

\maketitle

\section{Introduction and Background}

Recall that a \emph{preorder} on a set $E$ is a relation $\leq$ on $E$ that is reflexive and transitive. 
If $\leq$ is also antisymmetric, meaning $a \leq b$ and $b \leq a$ together imply $a = b$, then $\leq$ is called a \emph{partially ordered set}, or \emph{poset}.
A simple example of a preorder that is not a partial order is the set $D_n^{\pm}$ of integer divisors of a positive integer $n$.
Although $-1$ and $1$ are both divisors of $n$ and of each other, $-1 \neq 1$.
Thus, $D_n^{\pm}$ is a preorder but not a poset.
However, to each preorder $\tau$ there is a natural quotient $\tau/\sim$ which is properly a poset: the relation $\sim$ where $a \sim b$ if and only if both $a \leq b$ and $b \leq a$ in $\tau$ is an equivalence relation and the quotient $\tau/\sim$ is a poset on $E/\sim$.
We will often use $\tilde\tau$ to denote $\tau/\sim$.
Additionally, we will occasionally need to refer to an element $x \in \tau$ and its corresponding equivalence class in $\tilde\tau$, which we denote by $\bar x$.
An equivalence class $\bar x$ is called a \emph{block} of $\tau$ or a \emph{vertex} of $\tilde\tau$.

A (\emph{convex}) \emph{polytope} $P \subseteq \RR^n$ is the convex hull of finitely many points in $\RR^n$; that is,
\[
    P = \conv\{v_1,\dots,v_k\} = \left\{\sum_{i=1}^k \lambda_iv_i \mid 0 \leq \lambda_1,\dots,\lambda_k \leq 1 \text{ and } \sum_{i=1}^k \lambda_i = 1\right\}.
\]
Equivalently, a polytope is the bounded intersection of a finite number of closed half-spaces in $\RR^n$.
If $P \neq \conv\{v_1,\dots,\hat{v}_i,\dots,v_k\}$ for every $i$, then $v_1,\dots,v_k$ are the \emph{vertices} of $P$. 
Additionally, if $v_i \in \ZZ^n$ for every $i$, then $P$ is a \emph{lattice} polytope.
While every polytope, lattice or not, has a vertex description and a half-space description, it is in general highly nontrivial to obtain one description from the other.

The relationship between polytopes and posets have an extensive history; see, e.g., \cite{StanleyTwoPosetPolytopes, ToricBruhat, LipschitzPolytopes, MarkedPosetPolytopes, OrderChainPolytopes, ReflexiveFromPosets, DoublePosetPolytopes, WachsPosetTopology}.
Recently, Athanasiadis and Chapoton \cite{AthanasiadisChapoton} have added to this corpus by initiating the study of preorder polytopes.
To define these, we recall how the notion of an ideal of a poset is extended to preorders.
Namely, an \emph{(order) ideal} of a preorder $\tau$ is any set $I = \pi^{-1}(\tilde I)$ where $\tilde I$ is an ideal of the poset $\tilde \tau$ and $\pi: \tau \to \tau/\sim$ is the canonical projection.
Observe that there is a one-to-one correspondence between ideals of $\tau$ and $\tilde \tau$. So for each ideal $I$ of $\tau$ we write $\tilde I$ for the corresponding ideal $\pi(I)$ of $\tilde \tau$.


\begin{defn}
    Suppose $\tau$ is a preorder on a finite set $E$.
    The \emph{preorder polytope} associated to $\tau$ is the polytope $Q_\tau \subseteq \RR^E$ 
    defined by
    \begin{equation}\label{eq: half-space description}
        \begin{aligned}
            x_e \geq 0 & \text{ for each } e \in E, \text{ and }\\
            \sum_{e \in I} x_e \leq |I| & \text{ for each ideal } I \text{ of } \tau.
        \end{aligned}  
    \end{equation}
    For a vertex $v$ of $Q_\tau$, a \emph{supporting (order) ideal} is an ideal $I$ of $\tau$ for which $\sum_{i \in I} v_i = |I|$.
\end{defn}


\textcolor{blue}{}

For example, consider $\tau = D^{\pm}_6$.
The preorder polytope is then defined by $x_i \geq 0$ for each $i \in \{\pm 1, \pm 2, \pm 3, \pm 6\}$ as well as
\[\begin{aligned}
    x_{-1} + x_1 &\leq 2, \\
    x_{-1} + x_1 + x_{-2} + x_2 &\leq 4, \\
    x_{-1} + x_1 + x_{-3} + x_3 &\leq 4, \\
    x_{-1} + x_1 + x_{-2} + x_2 + x_{-3} + x_3 &\leq 6 \\
    x_{-1} + x_1 + x_{-2} + x_2 + x_{-3} + x_3 + x_{-6} + x_6 &\leq 8.
\end{aligned}\]
the resulting polytope $Q_{D_6^{\pm}}$ is $8$-dimensional with $93$ vertices and has normalized volume $5891328$.


Preorder polytopes can be viewed as reminiscent of chain polytopes, though chain polytopes differ by requiring $\tau$ itself be a poset and, instead of $\sum_{e \in I} x_e \leq |I|$ for each ideal $I$, one requires $\sum_{e \in C} x_e \leq 1$ for every chain $C$ in $\tau$.
On the other hand, while chain polytopes are well-understood, the novelty of preorder polytopes means that relatively little is known about them.
Chapoton \cite{Chapoton}, using the language of     \emph{arbor polytopes}, studied $Q_\tau$ in the case where $\tilde\tau$ is a \emph{tree poset}, meaning the Hasse diagram of $\tilde\tau$ is a tree.
There, Chapoton emphasized the study of lattice points in $Q_\tau$, such as creating a poset $P_{\tilde\tau}$ from the points and studying the $f$- and $h$-vector of $P_{\tilde\tau}$.
He also conjectured an expression for the Ehrhart polynomial of $Q_\tau$ in terms of the (shifted) Zeta polynomial of $P_{\Rev(\tilde\tau)}$.  
In \cite{AthanasiadisChapoton}, where preorder polytopes were introduced, the authors continued putting emphasis on lattice points.
They extended and proved Chapoton's conjecture on the Ehrhart polynomial of $Q_\tau$ \cite[Theorem 1.3]{AthanasiadisChapoton}, showed that $Q_\tau$ is always (unimodularly equivalent to) a lattice generalized permutohedron, and provided many more conjectures.
One of these conjectures \cite[Conjecture 6.3]{AthanasiadisChapoton}, on the Ehrhart $h^*$-polynomial of the dual of $Q\tau$ when $\tau$ is an ordinal sum, was subsequently proven by Luo \cite{Luo}.
Additional study on the lattice points was recently given by Zhong \cite{PreorderSupportEnumerators}.

In this work, we study the vertices of preorder polytopes under various conditions.
In Section~\ref{sec: flow} we show in Proposition~\ref{prop: rooted trees give flow polytopes} that if $\tau$ is a preorder for which the Hasse diagram of $\tilde\tau$ is the disjoint union of trees having a maximum element, then $Q_\tau$ is a flow polytope.
This allows us to use known results on flow polytopes to give combinatorial formulas for the number of vertices of $Q_{\tau}$ (Corollary~\ref{cor: vertices of tree preorders}).
Moreover, in this case, in Proposition~\ref{prop: cubes} we show that $Q_\tau$ is combinatorially a cube.
These cubes are, in general, distinct from Pitman-Stanley polytopes.

We then present several results on preorder polytopes for general preorders in Section~\ref{sec: general}.
In Proposition~\ref{prop: intersection} we show that $Q_\tau$ can always be expressed as the intersection of Pitman-Stanley polytopes, in particular an intersection of combinatorial cubes when $\tau$ is itself a poset.
By generalizing the notion of linear extensions of posets to preorders, we prove in Theorem~\ref{thm: breaking ties equality} that $Q_\Lambda$ is a union of polytopes $Q_\lambda$ when $\Lambda$ is a \emph{linear preorder} and $\lambda$ are total orders obtained by breaking ties of $\Lambda$.
We use this fact to show in Theorem~\ref{thm: vertices of tau subset of union of linear exts} that each vertex of $Q_\tau$ is a vertex of $Q_\Lambda$ for some linear extension $\Lambda$ of $\tau$ that has had its ties broken. 

As an application, in Section~\ref{sec: application} we find an explicit formula for the number of vertices of $Q_{\tau(n)}$ where $\tau(n) = C_n \times C_2$ and $C_n$ denotes the $n$-element chain poset.
The resulting formula coincides with the number of posets of a particular class.
Our proof interprets the ideals of $\tau(n)$ as Young diagrams and applies generating function arguments; finding a direct bijection between the vertices of $Q_{\tau(n)}$ and the posets remains an open question.

\section{Tree posets with $\hat{1}$}\label{sec: flow}

If the Hasse diagram of a poset $\Pi$ is a tree, then $\Pi$ is called a \emph{tree poset}.
In this section, we consider preorders $\tau$ such that $\tilde\tau$ is a tree poset with a unique maximal element, which we denote by $\hat{1}$.
Since $Q_{\tau + \tau'} = Q_\tau \times Q_{\tau'}$, the results in this section extend to preorders whose associated posets $\tilde\tau$ are forests where each component has a maximum.
In these cases, it will turn out that the vertices can be described in the language of flow polytopes.

Let $G$ be a directed acyclic graph (DAG) on $[n] = \{1,2,\dots,n\}$ such that, without loss of generality, if $i \to j$ is an edge, then $i < j$.
For a vertex $i$ of $G$, we define $\In(i)$ to be the set of edges of the form $j \to i$ and $\Out(i)$ to be the set of edges of the form $i \to j$. 
A \emph{netflow vector} on $G$ is a vector $a = (a_i) \in \ZZ^n$ for which $\sum a_i = 0$.
An \emph{$a$-flow} of $G$ is a vector $f = (f_e) \in \RR_{\geq 0}^{E(G)}$ such that the equation
\[
    \sum_{e \in \Out(i)} f_e - \sum_{e \in \In(i)} f_e = a_i
\]
holds for all $i \in [n]$.
The \emph{flow polytope} of $G$, denoted $\calF_G(a)$, is the set of all unit $a$-flows on $G$, that is, the $a$-flows $f$ for which $\sum f_e = 1$.

Flow polytopes have received increasing attention in recent years due to their contributions to representation theory, combinatorics, and more. 
As a result, there has been a substantial amount of results established regarding their face structure.
By expressing $Q_\tau$ as a flow polytope, we will be able to make use of these prior results.

\begin{prop}\label{prop: rooted trees give flow polytopes}
    Suppose $\tau$ is a preorder on $E$ and $\tilde\tau$ has ground set $S_1,\dots,S_k$.
    If $\tilde\tau$ is a tree poset with $\hat 1$, then $Q_{\tau}$ is unimodularly equivalent to $\calF_{D(\tau)}(a)$ where $a = (|S_1|,\dots,|S_k|,-|E|)$ and $D(\tau)$ is the DAG on $\{S_1,\dots,S_k, t\}$ whose edges are determined as follows:
    \begin{itemize}
        \item there is an edge $S_i \to S_j$ if and only if $S_i \lessdot S_j$ in $\tilde\tau$,
        \item are exactly $|S_i|$ edges of the form $S_i \to t$ for each $S_i \neq \hat{1}$ and $|S_i|+1$ edges of the form $S_i \to t$ for $S_i = \hat{1}$.
    \end{itemize}
\end{prop}

\begin{figure}
    \begin{center}
        \includegraphics[scale=1.1]{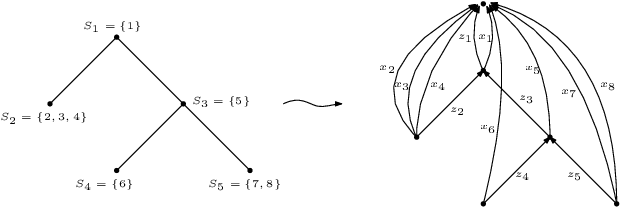}
    \end{center}
    \caption{The Hasse diagram of $\tilde\tau$, left, of a tree poset with $\hat{1}$, and the corresponding DAG $D(\tau)$, right.
    The preorder polytope $Q_{\tau}$ is unimodularly equivalent to the flow polytope $\calF_{D(\tau)}(m)$.}\label{fig: tree to DAG}
\end{figure}

\begin{proof}
    Consider the inequalities \eqref{eq: half-space description} defining $Q_{\tau}$.
    Since disconnected order ideals result in redundant inequalities, all of the defining supporting order ideals are principal, and we will have one for each $S_i \in \tilde\tau$.
    
    For the inequality obtained from the ideal generated by $S_i$,
    \[
        \sum_{\substack{x_e \in S_j \\ S_j \leq S_i}} x_e \leq \sum_{S_j \leq S_i} |S_j|,
    \]
    we introduce a slack variable $z_i$.
    By setting 
    \[
        H_i(x,z) = z_i + \sum_{\substack{e \in S_j \\ S_j \leq S_i}} x_e
    \]
    we obtain the set of equalities
    \[
        H_i(x,z) = \sum_{S_j \leq S_i} |S_j|.
    \]
    Hence, replacing each $H_i(x,z)$ with $H_i(x,z) - \sum_{S_j \lessdot S_i} H_j(x,z)$ and replacing each $\sum_{S_j \leq S_i} |S_j|$ with $|S_i|$, we obtain a unimodularly equivalent polytope defined by $x_e \geq 0$ for all $e \in E$ and
    \begin{equation}\label{eq: D(tau) equations}
        x_i - \sum_{S_j \lessdot S_i} z_i + \sum_{e \in S_i} x_e = |S_i|.
    \end{equation}
    Additionally, there is no effect by introducing the redundant equation
    \[
        -\sum_{e \in E} x_e = -\sum_{i=1}^k |S_i| = -|E|.
    \]

    Observe that the variables appearing in the equations \eqref{eq: D(tau) equations} are associated to the edges of $D(\tau)$ as illustrated in Figure~\ref{fig: tree to DAG}. 
    Setting $a = (|S_1|,\dots,|S_k|,-|E|)$ 
    obtains the defining inequalities for $\calF_{D(\tau)}(a)$.
\end{proof}
    
Applying \cite[Lemma 3.1]{Hille} we immediately obtain a description of the vertices of $\calF_{D(\tau)}(a)$.
Reversing the unimodular equivalence described in the proof above produces the vertices of $Q_{\tau}$.

\begin{cor}\label{cor: vertices of tree preorders}
    The vertices of $Q_{\tau}$ are in bijection with the $a$-flows on $D(\tau)$ which are supported on a subtree of $D(\tau)$.
\end{cor}

The approach to proving Proposition~\ref{prop: rooted trees give flow polytopes} has been used before in related settings centering around Pitman-Stanley polytopes.

\begin{defn}
    Given a vector $m = (m_i) \in \RR_{\geq 0}^n$, the \emph{Pitman-Stanley polytopes} associated to $m$ is
    \[
        \PS(m) = \{ (x_1, \dots, x_n) \in \RR_{\geq 0}^n \mid x_1 + \cdots + x_i \leq m_1 + \cdots + m_i \text{ for all } 1 \leq i \leq n\}.
    \]
\end{defn}

The previous proof strategy was used in \cite[Example 16]{BaldoniVergne} to show that Pitman-Stanley polytopes are (unimodularly equivalent to) flow polytopes.
Dugan et al.~\cite{DuganEtAl} adapted this strategy to show that a generalized form of Pitman-Stanley polytopes are also flow polytopes.

When each $m_i$ is positive, Pitman and Stanley themselves \cite[Theorem 19]{PitmanStanley} proved that $\PS(m)$ is combinatorially a cube.
It is also true that $Q_{\tau}$ is a combinatorial cube under mild additional conditions.

\begin{prop}\label{prop: cubes}
    If $\tau$ is a poset whose components are tree posets with $\hat{1}$, then $Q_\tau$ is a combinatorial cube.
\end{prop}

\begin{proof}
    Identify the vertex set of $\tau$ with $[n]$.
    If $n = 1$ then $Q_\tau$ is the $1$-dimensional line segment.
    Suppose, then, that $Q_\tau$ is a cube for any poset $\tau$ on at most $n-1$ vertices.
    
    For $n \geq 2$, partition the supporting hyperplanes of $Q_{\tau}$ into the pairs 
    \[
        H_1 = \{x \in \RR^n \mid x_i = 0\} \quad \text{ and } H_2 = \left\{x \in \RR^n \mid \sum_{j \in I(i)} x_i = |I(i)|\right\}
    \]
    where $I(i)$ is the ideal in $\tau$ generated by $i$.
    By excluding the pair $x_{\hat{1}} = 0$ and $\sum_{j \in I(\hat{1})} x_i = |I(\hat{1})|$, the remaining hyperplanes are the defining hyperplanes for $R = Q_{\tau_1} \times Q_{\tau_2} \times \cdots \times Q_{\tau_k} \times \RR$ where $\tau_1,\dots,\tau_k$ are the components of $\tau \setminus \{\hat{1}\}$. 
    Induction tells us that the product $Q_{\tau_1} \times Q_{\tau_2} \times \cdots \times Q_{\tau_k}$ is a combinatorial cube. 
    
    Now, observe that neither $H_1$ nor $H_2$ are parallel with any facet of $R$, so the region in $R$ above $H_1$ and below $H_2$ is 
    indeed bounded. 
    Additionally, $H_1 \cap H_2 = \emptyset$ in $R$: if they were to intersect, then $H_2$ could be expressed as
    \[
        H_2 = \left\{x \in \RR^n \mid \sum_{e < \hat{1}} x_e = |I(\hat{1})|\right\}.
    \]
    However, $I(\hat{1}) \setminus \{\hat{1}\}$ is an ideal of $\tau$, and so the points of $Q_\tau$ must satisfy
    \[
        \sum_{e < \hat{1}} x_e = |I(\hat{1}) \setminus \{\hat{1}\}| = |I(\hat{1})| - 1,
    \]
    which is a contradiction.
    Thus, the inequalities defining $Q_\tau$ form a combinatorial cube.
\end{proof}

Although $\PS(m)$ is a cube when $m$ consists entirely of positive integers, the cubes described in Proposition~\ref{prop: cubes} are generally not unimodularly equivalent to Pitman-Stanley polytopes.
For example, consider the poset on $\{1,2,3\}$ with $1 \lessdot 3$ and $2 \lessdot 3$.
The corresponding preorder polytope has (Euclidean) volume $2$ while the Pitman-Stanley polytope $\PS(a_1,a_2,a_3)$ has volume
\[
    a_1a_2a_3 + \frac{1}{2}a_1^2a_2 + \frac{1}{2}a_1a_2^2 + \frac{1}{2}a_1^2a_3 + \frac{1}{6}a_1^3
\]
as noted in \cite[Equation (1)]{PitmanStanley}.
For $\PS(m_1,m_2,m_3)$ to be a lattice polytope, each $a_i$ must be an integer.
However, one can easily verify that the above volume polynomial cannot attain $2$ using integers. 

\section{General preorders}\label{sec: general}

Formulas, even combinatorial ones, for the number of vertices of $Q_{\tau}$ for a general preorder $\tau$ appear challenging to produce. 
Despite this challenge, we show in this section that there are still simple ways to describe the vertices of $Q_{\tau}$ in terms of vertices of Pitman-Stanley polytopes. 
One of the key ingredients is the following lemma.

\begin{lem}\label{lem: unions and intersections}
    Let $\tau$ be any preorder.
    If $\calI$ is the set of supporting order ideals in $\tau$ for a vertex $v \in Q_\tau$, then $\calI$ is closed under unions and intersections.
\end{lem}

\begin{proof}
    Let $I, J \in \calI$.
    Suppose first that $I \cap J \notin \calI$.
    Then 
    \[
        \sum_{e \in I \cap J} x_e > |I \cap J| \text{ or } \sum_{e \in I \cap J} x_e < |I \cap J|.
    \]
    The first case is impossible since $I \cap J = \pi^{-1}(\tilde I \cap \tilde J)$ is another ideal of $\tau$ and, by definition, the sum $\sum x_e$ over $I \cap J$ is at most $|I \cap J|$. 
    For the second case, observe that
    \begin{equation}\label{eq: split sum}
        \sum_{e \in I \cup J} x_e = \sum_{e \in I} x_e + \sum_{e \in J} x_e  - \sum_{e \in I \cap J} x_e.
    \end{equation}
    Since $I$ and $J$ are supporting ideals, this sum becomes
    \[
        |I| + |J| - \sum_{e \in I \cap J} x_e > |I| + |J| - |I \cap J| = |I \cup J|.
    \]
    However, since $I \cup J$ is an order ideal, we know $\sum_{e \in I \cup J} x_e \leq |I \cup J|$.
    Thus, $I \cap J \in \calI$.
    Applying this to the left side of \eqref{eq: split sum} establishes $I \cup J \in \calI$ as well.
\end{proof}

Recall that if $\Pi$ is a poset on the ground set $E$, then a \emph{linear extension} of $\Pi$ is a total order $\Lambda$ on $E$ such that $x \leq_\Lambda y$ whenever $x \leq_\Pi y$. 
Let $\calL(\Pi)$ denote the set of linear extensions of $\Pi$.
We can expand the notion of a linear extension to preorders as follows. 

\begin{defn}
    A \emph{linear extension} of a preorder $\tau$ is a relation $\Lambda$ such that $x \le_{\Lambda} y$ if and only if $\bar x \le_{\tilde \Lambda} \bar y$ in $\tilde \tau$ for some fixed linear extension $\tilde \Lambda$ of $\tilde \tau$.
\end{defn}

To illustrate, let $E = \{a,b,c,d\}$ and suppose that $\tau$ is the preorder defined by
    \[
    a \le b,\quad  b \le a,\quad 
    c \le d,\quad  d \le c.
    \]
    Then $\tilde \tau$ is a poset with two vertices $\bar a = \bar b = \{a,b\}$ and $\bar c = \bar d = \{c, d\}$, which are incomparable. 
    Thus $\tilde \tau$ has two linear extensions given by
    \[
    \tilde \Lambda_1 : \bar a \le \bar c
    \quad \text{and} \quad
    \tilde \Lambda_2 : \bar c \le \bar a.
    \]
    The linear extension $\Lambda_1$ of $\tau$ associated to $\tilde \Lambda_1$ is defined by all relations of $\tau$ together with
    \[
    \Lambda_1 : a \le c,\ a \le d,\ b \le c,\ b \le d.
    \]
    Note that $\Lambda_1$ is not a total order but it is a preorder with the same blocks as $\tau$.

    This language now allows us to express preorder polytopes as intersections of preorder polytopes arising from linear extensions.

\begin{prop}\label{prop: intersection}
    For any preorder $\tau$, we have
    \[
    Q_\tau = \bigcap_{\Lambda \in \calL(\tau)} Q_\Lambda.
    \]
\end{prop}

\begin{proof}    
    First suppose $x \in Q_{\tau}$.
    Then $x_e \geq 0$ for each $e \in E$ and, for each ideal $I$ of $\tau$, 
    \begin{equation}\label{eq: supporting eqn from tildetau}
        \sum_{e \in I} x_e \leq |I|.
    \end{equation}
    Fix $\Lambda \in \calL(\tau)$. Observe that $x_e \ge 0$ for each $e$ and every ideal of $\Lambda$ is an ideal of $\tau$. So by \eqref{eq: supporting eqn from tildetau}, we have $x \in Q_\Lambda$. Since $\Lambda$ was arbitrary, we have $x \in \bigcap_{\Lambda \in \calL(\tau)} Q_\Lambda$.
    
    Now suppose $x \in Q_{\Lambda}$ for every $\Lambda \in \calL(\tau)$. Consider an ideal $I$ of $\tau$.  
    It is possible to choose a linear extension $\Lambda$ of $\tau$ for which $x \le_{\Lambda} y$ for all $x \in I$ and $y \in E \setminus I$. Hence $I$ is an ideal of $\Lambda$ for some $\Lambda$ and so \eqref{eq: supporting eqn from tildetau} holds from the assumption $x \in Q_\Lambda$.
    Since $I$ is an arbitrary ideal of $\tau$, it follows that $x \in Q_{\tau}$.
\end{proof}

By definition, if $\tau$ is a preorder on $E$ with corresponding poset $\tilde\tau$ on $\{S_1,\dots,S_k\}$, then $\Lambda \in \calL(\tau)$ has a corresponding linear extension $\tilde\Lambda \in \calL(\tilde\tau)$.
Without loss of generality we may assume that this linear extension is $\tilde\Lambda: S_1 \lessdot S_2 \lessdot \cdots \lessdot S_k$. 
Thus $Q_{\Lambda}$ is defined by $x_e \geq 0$ for each $e \in E$ and 
\[
    \sum_{\substack{j \in [i] \\ e \in S_j}} x_e \leq \sum_{j = 1}^i |S_j|.
\]
for each $i = 1, \dots, k$.
In other words, the polytope is $Q_{\Lambda} = \PS(m)$ where
\[
    m = (|S_1|, \underbrace{0, \dots, 0}_{|S_1|-1}, |S_2|, \underbrace{0, \dots, 0}_{|S_2|-1}, \dots, |S_k|, \underbrace{0, \dots, 0}_{|S_k|-1}).
\]

The following corollary is therefore an immediate consequence of Proposition~\ref{prop: intersection}.

\begin{cor}
    Every preorder polytope $Q_\tau$ is an intersection of Pitman-Stanley polytopes.
    Moreover, if $\tau$ is a poset, then $Q_\tau$ is an intersection of combinatorial cubes.
\end{cor}

In general there is no reason to expect the intersection of lattice polytopes to be lattice polytopes.
Nevertheless, $Q_\tau$ is indeed always lattice \cite[Theorem 1.4]{AthanasiadisChapoton}. 
The proof of this fact makes use of expressing $Q_{\tau}$ as a Minkowski sum of certain simplices.
More specifically, $Q_{\tau}$ is a generalized permutohedron of the form $P_n^y(\{y_I\})$ for certain nonnegative integers $y_I$; see \cite[Section 6]{Postnikov} for the precise definition. 

It is well-known (and a nice exercise to show) that if $P = P_1 + \cdots + P_k$ is a Minkowski sum of polytopes, then $V(P) \subseteq V(P_1) + \cdots + V(P_k)$.
Thus, to identify the vertices of $Q_\tau$, a naive strategy is to obtain a set of Minkowski summands for $Q_\tau$, compute the Minkowski sum of the set of vertices, and determine whether each resulting lattice point satisfies at least $\dim(Q_\tau)$ of the defining inequalities \eqref{eq: half-space description}.
We provide an alternate strategy which relies on the following refinement of linear extensions for preorders.

\begin{lem}\label{lem: vertex block support}
    Let $\tau$ be a preorder and $x \in Q_\tau$ a vertex. Let $\supp(x) = \{i \in E : x_i \neq 0\}$ be the support of $x$. For each block $S \subseteq E$ of $\tau$ we have that
    $
    |\supp(x) \cap S| \le 1. 
    $
\end{lem}

\begin{proof}
Suppose by contradiction that there are two distinct coordinates $a, b \in S$ such that $x_a \neq 0$ and $x_b \neq 0$. Then we may construct two points $x'$ and $x''$ obtained from $x$ by the following modifications: 
\[
x'_a = x_a + \varepsilon,\quad x'_b = x_b - \varepsilon,\quad
x''_a = x_a - \varepsilon,\quad x''_b = x_b + \varepsilon,
\]
where $\varepsilon > 0$ is taken small enough so that $x'_a$, $x'_b$, $x''_a$, $x''_b$ are all positive. It follows that $x'$ and $x''$ satisfy all hyperplane inequalities defining $Q_\tau$, thus they both lie in $Q_\tau$. However $x$ is the midpoint of the interval between $x'$ and $x''$ entirely contained in $Q_\tau$, hence $x$ is not a vertex. This is a contradiction and so there is at most one index $a \in S$ such that $x_a \neq 0$.
\end{proof}

\begin{lem}\label{lem: preorder vertex support}
    Let $\tau$ be a preorder and $x \in Q_\tau$ a vertex.
    Let $\calI$ be the set of supporting ideals for $x$ considered as a poset under inclusion.
    Let $\calC = \{\emptyset = I_0 \subseteq I_1 \subseteq I_2 \subseteq \dots \subseteq I_k\}$ be a maximal chain in $\calI$.
    For each $i \in [k]$, there exists a unique element $a \in I_i \setminus I_{i-1}$ such that $x_a \neq 0$. Moreover, $a$ lies in the unique block of $I_i \setminus I_{i-1}$. 
\end{lem}


\begin{proof}
    Fix $i \in [k]$. First we show existence. 
    Suppose that $a \in I_i \setminus I_{i-1}$ is a maximal element with respect to $\tau$. If $x_{b} = 0$ for all $b \in [a]$ then observe that $I_i \setminus [a]$ is an order ideal but since $I_i \in \calI$ is a supporting ideal
    \[
    |I_i \setminus [a]| < |I_i| = \sum_{b \in I_i} x_b = \sum_{b \in I_i \setminus [a]} x_b,
    \]
    which contradicts the half-space definition of $Q_\tau$. Thus $x_b \neq 0$ for some $b \in [a]$.

    Suppose that $I_i \setminus I_{i-1}$ contains at least two distinct maximal elements $a$ and $b$ that belong to different blocks of $\tau$. By the above, we may assume without loss of generality that $x_a \neq 0$ and $x_b \neq 0$. By Lemma~\ref{lem: vertex block support}, we have that all other coordinates of $x$ in the blocks containing $a$ and $b$ are zero. Let $I(a) = I_i \setminus [a]$ and $I(b) = I_i \setminus [b]$. Since $I(a)$ and $I(b)$ are ideals we have
    \[
    |I(a)| \ge \sum_{c \in I(a)} x_c = |I_i| - x_a
    \quad \text{and} \quad
    |I(b)| \ge \sum_{c \in I(b)} x_c = |I_i| - x_b. 
    \]
    Suppose that both of these inequalities is strict. Then we construct points $x'$ and $x''$ from $x$ with a small perturbation
    \[
    x'_a = x_a + \varepsilon,\quad
    x'_b = x_b - \varepsilon,\quad
    x''_a = x_a - \varepsilon,\quad
    x''_b = x_b + \varepsilon,
    \]
    where $\varepsilon > 0$ is small enough so that the above inequalities hold for points $x'$ and $x''$. But then $x'$ and $x''$ lie in $Q_\tau$ because they satisfy all the defining inequalities, hence their mid-point $x$ is not a vertex, which is a contradiction. Therefore, one of the above inequalities is an equality. Without loss of generality assume that $|I(a)| = |I_i| - x_a$. So we have that $I(a)$ is a defining order ideal for $x$ that lies strictly between $I_{i-1}$ and $I_i$, which contradicts the maximality of the chain $\calC$. So $I_i \setminus I_{i-1}$ contains a unique maximal element $a$, for which we may assume that $x_a \neq 0$.

    It remains to show that there are no other elements $b \in I_i \setminus I_{i-1}$ such that $x_b \neq 0$. Assume by contradiction that such $b$ exists and without loss of generality assume that it is the minimum such element with respect to $\tau$. By the above we have $b < a$. Consider the down-set of $\{b\} \cup I_{i-1}$, which we will denote $b^\downarrow$. Since $b^{\downarrow}$ is an order ideal of $\tau$ it follows that 
    \[
    \sum_{c \in b^\downarrow} x_c \le |b^\downarrow|,
    \quad \text{hence} \quad
    \sum_{c \in b^\downarrow \setminus I_{i-1}} x_c \le |b^\downarrow| - |I_{i-1}|.
    \]
    By assumption, there are no elements less than $b$ in $I_i \setminus I_{i-1}$ and so by Lemma~\ref{lem: vertex block support}, we have $x_b \le |b^\downarrow| - |I_{i-1}|
    $. If this inequality is an equality, then $b^\downarrow$ is a supporting order ideal of $x$ that lies strictly between $I_{i-1}$ and $I_i$, which contradicts the maximality of the chain $\calC$. So, we have a strict inequality $x_b < |b^\downarrow| - |I_i|
    $. Since $x_b > 0$ and $I_i$ is a supporting order ideal for $x$, it follows that $x_a < |I_i| - |I_{i-1}|$.

    But now, we may construct two points $x'$ and $x''$ from $x$ with the small perturbations
    \[
    x'_a = x_a + \varepsilon,\quad
    x'_b = x_b - \varepsilon,\quad
    x''_a = x_a - \varepsilon,\quad
    x''_b = x_b + \varepsilon,
    \]
    where $\varepsilon > 0$ is small enough so that all the strict inequalities above hold. Moreover, the points $x'$ and $x''$ lie in $Q_\tau$ because they satisfy all the defining inequalities. However the mid point of the line connecting $x'$ and $x''$ is $x$, so it cannot be a vertex, which is a contradiction. This concludes the proof.
\end{proof}

\begin{cor}\label{cor: preorder vertex entry}
    With the notation of Lemma~\ref{lem: preorder vertex support}, we have $x_a = |I_i| - |I_{i-1}|$.
\end{cor}

\begin{proof}
    By Lemma~\ref{lem: preorder vertex support}, we have $x_a \neq 0$ and, by uniqueness, for all other indices $b \in I_i \setminus I_{i-1}$ we have $x_b = 0$. Since $I_i$ and $I_{i-1}$ are supporting order ideals of $x$, it follows that
    \[
    x_a = \sum_{b \in I_i \setminus I_{i-1}} x_b = \sum_{b \in I_i} x_b - \sum_{b \in I_{i-1}} x_b = |I_i| - |I_{i-1}|.
    \]
\end{proof}

Let $\tau$ be a preorder on $E$ and $\Lambda$ a linear extension. Recall that the blocks of $\Lambda$ are the blocks of $\tau$, i.e., inclusion-wise maximal subsets $U \subseteq E$ such that $a \le b$ and $b \le a$ for all $a,b \in U$. We say that a total order $\lambda$ is obtained by \emph{breaking ties in $\Lambda$} if $a \le_{\lambda} b$ implies that $a \le_{\Lambda} b$.

If $\lambda$ is a total order on $E$ then the vertices of $Q_\lambda$ are in bijection with subsets of $E$. The bijection is explicitly given as follows. Assume that $E = [n]$ and $\lambda$ is the usual ordering $1 < 2 < \dots < n$. Let $U \subseteq E$ be a subset and write $U = \{u_1 < \dots < u_k\}$ for some $u_i \in [n]$. By convention we take $u_0 = 0$. Then the corresponding vertex $v_U \in V(Q_\lambda) \subseteq \RR^n$ is defined by
\[
(v_U)_i = \begin{cases}
    u_j - u_{j-1} & \text{if } i = u_j \in U \text{ for some } j \in [k], \\
    0 & \text{if } i \notin U.
\end{cases}
\]
Note that by the argument given in \cite[Example 16]{BaldoniVergne}, the polytope $Q_\lambda$ is a Pitman-Stanley polytope. 

The following result describes the polytope $Q_{\Lambda}$ in terms of those of the form $Q_{\lambda}$. In particular, we describe the vertices of $Q_{\Lambda}$. 

\begin{thm}\label{thm: breaking ties equality}
    Let $\tau$ be a preorder on $E$ and $\Lambda$ a linear extension. Let $C_\Lambda$ be the collection of total orders of $E$ obtained by breaking ties in $\Lambda$. Then
    \[
    Q_\Lambda = \bigcup_{\lambda \in C_\Lambda} Q_\lambda.
    \]
    
    Further, let $\lambda : e_1 < e_2 < \dots < e_k \in C_\Lambda$ be a total order obtained by breaking lies in $\Lambda$, so that the blocks $S_1,\dots,S_\ell$ of $\Lambda$ are
    \[
    S_1 = \{e_1, \dots, e_{m_1}\} <_{\Lambda} S_2 = \{e_{m_1+1}, \dots, e_{m_2}\} <_{\Lambda} \dots <_{\Lambda} S_\ell = \{e_{m_{\ell - 1} + 1}, \dots, e_k\},
    \]
    for some $1 \le m_1 < m_2 < \dots < m_{\ell-1} < m_\ell = k$. Recall that the vertices of $Q_\lambda$ are in bijection with subsets of $E$, and write $v_U \in V(Q_\lambda)$ for the vertex corresponding to the subset $U \subseteq E$. Then
    \[
    v_U \in V(Q_\Lambda) \text{ if and only if } U \subseteq \{m_1, m_2, \dots, m_\ell \}.
    \]
    In fact, every vertex of $Q_\Lambda$ arises in this way. 
    Thus, the vertices of $Q_\Lambda$ are in bijection with subsets $U \subseteq E$ such that $|U \cap S_i| \le 1$ for each $i \in [\ell]$.
\end{thm}

\begin{proof}
    First we prove that $Q_\Lambda = \bigcup_{\lambda \in C_{\Lambda}} Q_\lambda$. Note that, for each $\lambda \in \Lambda$, the set of inequalities defining $Q_\Lambda$ is a subset of those defining $Q_\lambda$, hence $Q_\lambda \subseteq Q_\Lambda$. For the reverse inclusion, take a point $x \in Q_\Lambda$. We will construct a total order $\lambda$ for which $x \in Q_\lambda$.

    Let $S_1, \dots, S_\ell$ be the blocks of $\Lambda$ such that the union of the first $j$ blocks consists of entries $1, \dots, m_j$, using notation from the statement. By possibly reordering the indices, we may assume that the entries of $x$ are weakly increasing within each block, i.e., we have
    \[
    x_1 \le x_2 \le \dots \le x_{m_1}, \quad
    x_{m_1 + 1} \le \dots \le x_{m_2}, \quad 
    \dots, \quad
    x_{m_{\ell - 1} + 1} \le \dots \le x_{k}.
    \]
    We define $\lambda$ obeying these inequalities, so $1 <_\lambda 2 <_\lambda \dots <_\lambda k$.
    The defining inequalities for $Q_\Lambda$ give us
    \[
    x_i \ge 0 \text{ for all } i\in E \text{ and }
    \sum_{i \le_{\lambda} m_j} x_i \le |S_1| + |S_2| + \dots + |S_j| = m_j
    \]
    for each $j = 1,\dots, k$.
    It remains to show that for any $j \in E$ we have $\sum_{i \le j} x_i \le j$. 
    
    Assume by contradiction that there is some smallest $j \in E$ such that $\sum_{i \le j} x_i > j$.  Suppose that $j \in S_a$ for some $a \in [\ell]$. Clearly, we have $j < m_a$, otherwise by the inequalities for $Q_\Lambda$ we have $\sum_{i \le m_a} x_i \le m_a$. By minimality of $j$, we have $\sum_{i \le j-1} x_i \le j-1$. So we have
    \[
    1 < \sum_{i \le j} x_i - \sum_{i \le j-1} x_i = x_j \le x_{j+1} \le \dots \le x_{m_a}, 
    \]
    and so we have 
    \[
    \sum_{i \le m_a} x_i = \sum_{i \le j} x_i + \sum_{j < i \le m_a} x_i > j + (m_a - j) = m_a,  
    \]
    contradicting the inequalities of $Q_\Lambda$. Thus $x \in Q_\lambda$, which concludes the proof that $Q_\Lambda = \bigcup_{\lambda \in C_\Lambda} Q_\lambda$.

    \medskip The remainder of the result follows directly from Lemmas~\ref{lem: vertex block support}, \ref{lem: preorder vertex support} and Corollary~\ref{cor: preorder vertex entry} applied to the preorder $\Lambda$. 
    More precisely, let $x \in V(Q_\Lambda)$ be a vertex. Then, by Lemma~\ref{lem: vertex block support} we have that for each block $S$ of $\Lambda$ we have $|\supp(x) \cap S| \le 1$. So the elements of $\supp(x)$ are totally ordered by $\Lambda$. So we have $\supp(x) = U$ for some subset $U \subseteq \{m_1 < m_2 < \dots < m_\ell\}$, following the notation of the statement. Then, by Lemma~\ref{lem: preorder vertex support} and Corollary~\ref{cor: preorder vertex entry} we have that $x$ is exactly the vertex $v_U \in V(Q_\lambda)$ associated to the subset $U$. 
    On the other hand, if $v_U \in V(Q_\lambda)$ is a vertex for some subset $U$ satisfying the statement, then, by inspection, its supporting hyperplanes are a subset of the defining hyperplanes of $Q_\Lambda$. Since $Q_\lambda \subseteq Q_\Lambda$ by the first part, it follows that $v_U$ is a vertex of $Q_\Lambda$.
\end{proof}


Let us give a name to the subsets of $E$ that lead to vertices of $Q_\Lambda$.
Let $\tau$ be a preorder on $E$. We say that a subset $U \subseteq E$ is \emph{transverse} if for each block $S$ of $\tau$ we have $|S \cap U| \le 1$.
Note that the blocks of $\tau$ are the same as the blocks of $\Lambda$, so the condition on subsets in the previous theorem depends only on $\tau$.
Further, whenever we talk about a vertex of $Q_\Lambda$, again by the previous theorem we may assume it is of the form $v_U$ for some transverse subset $U \subseteq E$.

Putting our prior results together, we obtain the following.

\begin{thm}\label{thm: vertices of tau subset of union of linear exts}
    For any preorder $\tau$, we have
    \[
        V(Q_\tau) \subseteq \bigcup_{\Lambda \in \calL(\tau)} V(Q_{\Lambda}).
    \]
\end{thm}

\begin{proof}
    Let $x \in V(Q_\tau)$ and $\calI$ be the set of supporting ideals of $x$, where each $I \in \calI$ is an ideal of $\tau$.
    Consider $\calI$ as a poset under inclusion, and let $\calC = \{\emptyset = I_0 \subseteq I_1 \subseteq \cdots \subseteq I_k\}$ be a maximal chain in this poset. 
    Construct a linear extension $\tilde \Lambda$ of $\tilde \tau$ (equivalently a linear extension $\Lambda$ of $\tau$) for which each $I \in \calC$ is an order ideal in $\tilde \Lambda$.
    We will show that $x \in V(Q_{\Lambda})$.

    By Lemma~\ref{lem: preorder vertex support}, we have that for each $i \in [k]$, there exists a unique index $a_i \in I_i \setminus I_{i-1}$ such that $x_{a_i} \neq 0$ and moreover by Corollary~\ref{cor: preorder vertex entry}, we have that $x_{a_i} = |I_i| - |I_{i-1}|$. By Lemma~\ref{lem: vertex block support}, it follows that $\supp(x) \subseteq E$ is a transverse set. So, by Theorem~\ref{thm: breaking ties equality} we have that $x \in V(Q_\Lambda)$, which completes the proof.
\end{proof}

\begin{figure}
    \includegraphics[scale=1.75]{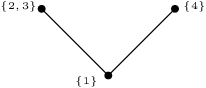}
    \caption{The Hasse diagram of the preorder $\tau$ in Example~\ref{ex: proof illustration}.}\label{fig: Hasse example}
\end{figure}

\begin{example}\label{ex: proof illustration}
    Let $\tau$ be the preorder on $[4]$ for which the Hasse diagram of $\tau$ is in Figure~\ref{fig: Hasse example}.
    There are two linear extensions of $\tau$, 
    \[
        \lambda: \{1\} \lessdot \{2, 3\} \lessdot \{4\} 
        \quad
        \text{ and }
        \quad
        \lambda': \{1\} \lessdot \{4\} \lessdot \{2, 3\},
    \]
    but each one has ties to break.
    This leads to the four total orders of $\tau$,
    \[\begin{aligned}
        \lambda_1: & \{1\} \lessdot \{2\} \lessdot \{3\} \lessdot \{4\}, \\
        \lambda_2: & \{1\} \lessdot \{3\} \lessdot \{2\} \lessdot \{4\}, \\
        \lambda'_1:& \{1\} \lessdot \{4\} \lessdot \{2\} \lessdot \{3\}, \text{ and } \\
        \lambda'_2:& \{1\} \lessdot \{4\} \lessdot \{3\} \lessdot \{2\}.
    \end{aligned}\]
    By the discussion immediately prior to Theorem~\ref{thm: breaking ties equality}, the preorder polytopes $Q_{\lambda_i},Q_{\lambda'_j}$ each have $16$ vertices which are explicitly computable via the map $U \subseteq [4] \mapsto v_U$.
    For example, the vertices of $Q_{\lambda_1}$ are the columns of the matrix 
    \[\begin{bmatrix}
        0 & 1 & 1 & 0 & 1 & 0 & 1 & 0 & 1 & 0 & 1 & 0 & 1 & 0 & 1 & 0 \\
        0 & 0 & 1 & 2 & 1 & 2 & 0 & 0 & 1 & 2 & 0 & 0 & 1 & 2 & 0 & 0 \\
        0 & 0 & 0 & 0 & 1 & 1 & 2 & 3 & 1 & 1 & 2 & 3 & 0 & 0 & 0 & 0 \\
        0 & 0 & 0 & 0 & 0 & 0 & 0 & 0 & 1 & 1 & 1 & 1 & 2 & 2 & 3 & 4 \\
    \end{bmatrix}\]
    Since $\lambda_2$ can be obtained from $\lambda_1$ by transposing $2$ and $3$, the vertices of $Q_{\lambda_2}$ are obtained from the above vertices by applying the same permutation to the indices of each vertex. 
    By Theorem~\ref{thm: breaking ties equality}, $V(Q_\lambda) \subseteq V(Q_{\lambda_1}) \cup V(Q_{\lambda_2})$. 
    Specifically, the vertices of $Q_\lambda$ are the columns of the matrix
    \[\begin{bmatrix}
        0 & 1 & 1 & 0 & 1 & 0 & 1 & 0 & 1 & 0 & 1 & 0 \\
         0 & 0 & 2 & 3 & 0 & 0 & 2 & 3 & 0 & 0 & 0 & 0 \\
         0 & 0 & 0 & 0 & 2 & 3 & 0 & 0 & 2 & 3 & 0 & 0 \\
         0 & 0 & 0 & 0 & 0 & 0 & 1 & 1 & 1 & 1 & 3 & 4 \\
    \end{bmatrix}.\]

    Applying the same reasoning to $\lambda'$, we find that the vertices of $Q_{\lambda'}$ are the columns of the matrix
    \[\begin{bmatrix}
         0 & 1 & 1 & 0 & 1 & 0 & 1 & 1 & 1 & 0 & 0 & 0 \\
         0 & 0 & 3 & 4 & 0 & 0 & 0 & 2 & 0 & 0 & 2 & 0 \\
         0 & 0 & 0 & 0 & 3 & 4 & 0 & 0 & 2 & 0 & 0 & 2 \\
         0 & 0 & 0 & 0 & 0 & 0 & 1 & 1 & 1 & 2 & 2 & 2 \\
    \end{bmatrix}.\]

    By Theorem~\ref{thm: vertices of tau subset of union of linear exts}, each vertex of $Q_\tau$ appears as a column in at least of the above two matrices.
    One may use the defining inequalities of $Q_\tau$ from here to show that the vertices are the columns of the matrix
    \[\begin{bmatrix}
         0 & 1 & 1 & 0 & 1 & 0 & 1 & 1 & 0 & 1 & 0 & 0 & 0 & 0 \\
         0 & 0 & 2 & 3 & 0 & 0 & 0 & 2 & 3 & 0 & 0 & 0 & 2 & 0 \\
         0 & 0 & 0 & 0 & 2 & 3 & 0 & 0 & 0 & 2 & 3 & 0 & 0 & 2 \\
         0 & 0 & 0 & 0 & 0 & 0 & 1 & 1 & 1 & 1 & 1 & 2 & 2 & 2 \\
    \end{bmatrix}.\]
\end{example}

\color{black}

The following proposition is useful in the special case where $\tau$ is a poset.

\begin{prop}\label{prop: association}
    If $\tau$ is a poset, then each vertex $Q_\tau$ is associated with a chain of order ideals
    \[
        \overline{I} : \emptyset = I_0 \subsetneq I_1 \subsetneq \cdots \subsetneq I_k \subsetneq \tau
    \]
    such that $I_i \setminus I_{i-1}$ has a unique maximal element for each $i = 1,\dots,k$.
    In particular, $\overline I$ corresponds to the vertex $x_{\overline I} \in \RR^E$ given by
    \[
        x_i = 
            \begin{cases}
                |I_j \setminus I_{j-1}| & \text{if } i = \max(I_j \setminus I_{j-1}) \\
                0 & \text{else}.
            \end{cases}
    \]
\end{prop}

\begin{proof}
    Denote by $\calV$ the set of chains described in the proposition statement. 
    From $\overline I \in \calV$ one may produce the non-decreasing sequence $(\max(I_j \setminus I_{j-1}))_{j = 1}^k$.
    For ease of notation, set $p_j = \max(I_j \setminus I_{j-1})$.
    The ordering $p_1 < p_2 < \cdots < p_k$ in $\tau$ may be extended to a total ordering $\Lambda$ of $\tau$.

    By definition, $x_{\overline I} \in V(Q_{\Lambda})$.
    To show that $x_{\overline I} \in V(Q_\tau)$, by Theorem~\ref{thm: vertices of tau subset of union of linear exts} it suffices to check that $x_{\overline I} \in Q_\tau$.
    This is an immediate consequence of the half-space description \eqref{eq: half-space description} of $Q_\tau$, hence $x_{\overline I} \in V(Q_\tau)$.

    Conversely, suppose $x \in V(Q_\tau)$.
    Again by Theorem~\ref{thm: vertices of tau subset of union of linear exts}, there is some linear extension $\Lambda$ of $\tau$ for which $x \in V(Q_{\Lambda})$.
    So, the values of $x$ are of the form
    \[
        x_j = 
            \begin{cases}
                i_{\ell} - i_{\ell - 1} & \text{if } j = i_{\ell} \\
                0 & \text{else}
            \end{cases}
    \]
    for some increasing chain $S = \{i_1 < i_2 < \dots < i_k\}$ in $\Lambda$.
    This corresponds to the chain $\overline{I}: \emptyset = I_0 \subsetneq I_1 \subsetneq \cdots \subsetneq I_k = \tau$ where
    \[
        I_j = \{i \in \tau \mid i <_{\Lambda} j\}
    \]
    for each $j \in S$.
    Thus, $x = x_{\overline I}$, as desired.
\end{proof}

We denote by $\calV_\tau$ the set of chains described in Proposition~\ref{prop: association}.
The association given in Proposition~\ref{prop: association} is not necessarily bijective.
For example, consider the poset on $[3]$ with $1 \lessdot 2,3$ and the vertex $(1,1,1)$.
This vertex is supported by all of the nonempty ideals of the poset, and
two distinct maximal chains associated to this vertex are
\[
    \emptyset \subseteq \langle 1 \rangle \subseteq \langle 2 \rangle \subseteq \langle 2,3 \rangle 
    \quad
    \text{ and }
    \quad
    \emptyset \subseteq \langle 1 \rangle \subseteq \langle 3 \rangle \subseteq \langle 2,3 \rangle.
\]
This obstruction is not insurmountable, though, as we demonstrate in the next section.


\section{Application: $C_n \times C_2$}\label{sec: application}

In this section we will focus specifically on the product of chains $\tau(n) = C_n \times C_2$.
To prove our next theorem, it will be helpful to
think of $\tau(n)$ as a rectangular Young diagram with two rows and $n$ columns. Its elements are boxes corresponding to the pairs $(a,b)$ with $1 \le a \le n$ and $1 \le b \le 2$. The ordering is $(a_1, b_1) \le (a_2,b_2)$ if and only if $a_1 \le a_2$ and $b_1 \le b_2$. We draw the Young diagrams so that the top-left box is $(1,1)$ and the bottom-right box is $(n,2)$.

Each ideal $I$ of $\tau(n)$ consists of the left-most $r_1$ boxes in the first row and the left-most $r_2 \le r_1$ boxes of the second row. In other words $I$ is a sub-diagram of $\tau(n)$ and we call this the subdiagram with \textit{shape $(r_1, r_2)$}.
Thus any chain $\overline{I}$ of ideals in $C_n \times C_2$ can be considered as a chain of Young diagrams that lie within the diagram for the partition $(n,n)$ of $2n$.

Recall that Proposition~\ref{prop: association} alone is not sufficient to count the vertices of $Q_{\tau(n)}$ as it does not necessarily give us a bijection. So, to form a bijection, we must therefore restrict ourselves to only a certain family of chains. We call this distinguished set the set of \textit{canonical chains}, defined below, and we will prove that they are in bijection with the vertices of $Q_{\tau(n)}$.

\begin{defn}
    A chain $\overline I = \{I_0 \subsetneq I_1 \subsetneq \dots \subsetneq I_k\} \in \calV_{\tau(n)}$ is \emph{canonical} if there is no subsequence $I_i \subsetneq I_{i+1} \subsetneq I_{i+2}$ in which $I_{i+1} \setminus I_i$ consists only of boxes in row $2$ and $I_{i+2} \setminus I_{i+1}$ consists only of boxes in row $1$. We call such subsequences \emph{forbidden}.
\end{defn}

Roughly, we can think of a forbidden subsequence as those ``looking like''

\begin{equation}\label{eq: disallowed diagram}
    \Diagram{5,2}
    \qquad
    \subseteq
    \qquad
    \Diagram[ribbons={[B]23}]{5,3}
    \qquad
    \subseteq
    \qquad
    \Diagram[ribbons={(B)23, (G)16}]{6,3}
\end{equation}

This leaves certain families of ``allowed'' consecutive subsequences. 
We list three important such families below:
\begin{equation}\label{eq: allowed diagram1}
    \Diagram{5,2}
    \qquad
    \subseteq
    \qquad
    \Diagram[ribbons={(B)16}]{6,2}
    \qquad
    \subseteq
    \qquad
    \Diagram[ribbons={(B)16, (G)23}]{6,3}
\end{equation}
and
\begin{equation}\label{eq: allowed diagram2}
    \Diagram{6,3}
    \qquad
    \subseteq
    \qquad
    \Diagram[ribbons={(B)16rcc}]{6,6}
    \qquad
    \subseteq
    \qquad
    \Diagram[ribbons={(B)16rcc, (G)17}]{7,6}
\end{equation}
and
\begin{equation}\label{eq: allowed diagram3}
    \Diagram{6,3}
    \qquad
    \subseteq
    \qquad
    \Diagram[ribbons={(B)16rcc}]{6,6}
    \qquad
    \subseteq
    \qquad
    \Diagram[ribbons={(B)16rcc, (G)17r}]{7,7}
\end{equation}


Intuitively, a canonical chain is one in which the second row plays ``catch-up'' with the first row. 
In a canonical sequence, once the first row stops growing, the second row must completely ``catch up'' to the first row before the first row is allowed to independently increase again.


\begin{prop}
    For each $x \in V(Q_{\tau(n)})$, there exists a unique canonical chain $\overline{I} \in \calV_{\tau(n)}$ such that $x = x_{\overline{I}}$.
\end{prop}

\begin{proof}
    If $x \in V(Q_{\tau(n)})$, then $x = x_{\overline{I}}$ for some $\overline{I} \in \calV_{\tau(n)}$. First we show the existence of a canonical chain. Intuitively, if $\overline{I}$ is not canonical, then we may repeatedly exchange the forbidden subsequences of the form \eqref{eq: disallowed diagram} with those of the form \eqref{eq: allowed diagram1} to obtain a canonical sequence.
    
    More precisely, suppose that $\overline I = \{I_0 \subsetneq I_1 \subsetneq \dots \subsetneq I_k\} \in \calV_{\tau(n)}$ and assume there is an index $i$ such that $I_i \subsetneq I_{i+1} \subsetneq I_{i+2}$ is a forbidden subsequence. We form the chain $\overline I' = \{I_0' \subsetneq I_1' \subsetneq \dots \subsetneq I_k'\}$ where $I_j' = I_j$ for each index $j  \neq i+1$ and 
    $
    I_{i+1}' = I_i \cup (I_{i+2} \setminus I_{i+1})
    $. By repeatedly applying this process, we form a sequence of chains 
    \[
    (\overline I^1 = \overline I,\, 
     \overline I^2 = \overline I',\, 
     \overline I^3, \dots ) 
     \quad \text{where} \quad
     \overline I^\ell = \{I^\ell_0 \subsetneq I^\ell_1 \subsetneq \dots \subsetneq I^\ell_k\} \in \calV_{\tau(n)}.
    \]
    
    To show that this process eventually terminates, for each chain $\overline I^\ell$ define a vector $\sigma^\ell \in \{0,1,\dots,k-1\}^{k-1}$ where $\sigma^\ell_j$ is the number of indices $0 \le i \le j$ such that $I^\ell_i \setminus I^\ell_{i+1}$ consists only of boxes in row $2$. By considering the natural coordinate-wise partial order on $\{0,1,\dots,k-1\}^{k-1}$, we observe that $\sigma^1 > \sigma^2 > \dots$ is a strictly decreasing chain. As there are finitely many elements in the poset, the process must eventually terminate. So we have shown that $x = x_{\overline I}$ for some canonical chain $\overline I \in \calV_{\tau(n)}$.

    To show uniqueness, suppose that $x_{\overline I} = x_{\overline J}$ for some canonical $\overline I, \overline J \in \calV_{\tau(n)}$. By Proposition~\ref{prop: association}, we have that $|\overline I| = |\overline J|$, so we may write 
    \[
    \overline I = \{I_0 \subsetneq I_1 \subsetneq \dots \subsetneq I_k \}
    \quad \text{and} \quad
    \overline J = \{J_0 \subsetneq J_1 \subsetneq \dots \subsetneq J_k \}.
    \]
    For each $0 \le i \le k$, we prove that $I_i = J_i$ by induction. Clearly $I_0 = \emptyset = J_0$ so we are done for the base case $i = 0$. Now suppose that $i \ge 1$ and $I_j = J_j$ for each $j \le i$. Since $\overline I, \overline J \in \calV_{\tau(n)}$, we have that $I_{i+1} \setminus I_i$ and $J_{i+1} \setminus J_i$ have a unique maximal element. If $\max(I_{i+1} \setminus I_i) = \max(J_{i+1} \setminus J_i)$ then it immediately follows that $I_{i+1} = J_{i+1}$. 
    
    Next, assume by contradiction that they are different. Then the maximal elements must lie in different rows of $\tau(n)$. Without loss of generality, assume that $\max(I_{i+1} \setminus I_i)$ lies in row $2$. Then, since $\overline I$ is canonical, the sequence $I_i \subsetneq I_{i+1} \subsetneq I_{i+2}$ must be of the form \eqref{eq: allowed diagram2} or \eqref{eq: allowed diagram3}. But now, by Proposition~\ref{prop: association} the coordinate $x_{\max (J_i)}$ is equal to the number of boxes in $J_{i+1} \setminus J_i$. Note that all boxes of $J_{i+1} \setminus J_i$ lie in the first row. However, the set $I_{i+1} \setminus I_i$ properly intersects $J_{i+1} \setminus J_i$. Since $x_{\max (J_i)} \neq 0$, there is an index $i' > i+1$ such that $\max I_{i'} = \max J_i$. Since $\overline I$ is canonical, it follows that $I_{i'} \setminus I_i$ is a set of boxes entirely contained in the first row. But, by the above, we have that $I_{i'} \setminus I_i$ is a proper subset of $J_{i+1} \setminus J_i$. So $x_{\overline I}$ is not equal to $x_{\overline J}$, which is a contradiction. This concludes the proof.
\end{proof}

We are now ready to enumerate the vertices of $Q_{\tau(n)}$.

\begin{thm}\label{thm: Pn x P2}
    The number of vertices of $Q_{\tau(n)}$ is
    \[\begin{aligned}
        a_n &= \frac{(1+\sqrt{3})(3+\sqrt{3})^n - (1-\sqrt{3})(3-\sqrt3)^n}{\sqrt{12}} \\
        &= \sum_{k = 0}^{\lfloor \frac{n+1}{2} \rfloor} 3^{n-k} \binom{n+1}{2k}
    \end{aligned}\]
\end{thm}

\begin{proof}
    Let $a_n$ denote the number of vertices of $Q_{\tau(n)}$.
    We will establish the first equation by showing that the generating function for $(a_n)_{n \geq 0}$ is 
    \[
        A(t) = \frac{1-2t}{1-6t+6t^2}.
    \]
    It is a routine exercise to then extract the first claimed formula for $a_n$.

    We will make use of two auxiliary sequences.
    The first sequence is defined as follows. For each $d \ge 0$ and $i \ge 0$, let $c_{d,i}$ denote the number of canonical chains $I_1 \subsetneq I_2 \subsetneq \cdots \subsetneq I_{\ell}$ of Young diagrams such that $I_1$ is the shape $(d,0)$ and $I_\ell$ is the shape $(d+i,j)$ for some $0 \le j \le d+i$. In particular, if $d = 0$ then $I_1 = \emptyset$. Taking a fixed value $d$, let $C_d(t) = \sum_{i \geq 0} c_{d,i}t^i$ denote the generating function for $(c_{d,i})_{i \geq 0}$.
    Since the canonical chains of $\tau(n)$ can be taken to have $I_1 = \emptyset$ and $I_\ell$ of shape $(r,s)$ for some $0 \le s \le r \le n$, we have
    \[
        a_n = c_{0,0} + c_{0,1} + \cdots + c_{0,n}
    \]
    and, by a standard generating function identity (see, e.g., \cite[Section 2.2]{Wilf}), $A(t) = C_0(t)/(1-t)$.
    
    For the second auxiliary sequence, let $h_{d,i}$ denote the number of canonical chains counted by $c_{d,i}$ with the condition that $I_2 \setminus I_1$ has at least one box in the second row.
    Let $H_d(t)$ denote its generating function.
    The next step is to identify recurrence relations for the generating function.
    We begin by examining $H_d(t)$ closely. Let $\overline{I} = \{I_1 \subsetneq \dots \subsetneq I_\ell\}$ be a canonical chain enumerated by $h_{d,i}$.
    
    Assume $\ell \ge 2$. If $I_2 \setminus I_1$ consists only of at most $d$ boxes in the second row, then the shape of $I_2$ is given by $(d,j)$ for some $0 < j \le d$. Now consider the possible shapes of $I_3$. Since $\overline I$ is canonical, $I_3 \setminus I_2$ cannot be entirely contained in the first row as $I_1 \subsetneq I_2 \subsetneq I_3$ would be a forbidden subsequence. Thus $I_3 \setminus I_2$ contains boxes in the second row. So, let us count the canonical chains starting $I_1 \subsetneq I_2$ and whose final entry $I_\ell$ has exactly $d+i$ boxes in the first row. By removing $I_1$ and cutting off the first $j$ columns of the diagram, we have that the number of such chains is $h_{d-j, i}$, which is the coefficient of $t^i$ in the generating function $H_{d-j}(t)$. So, by ranging over $j$, the generating function for all such canonical chains is $H_0(t) + H_1(t) + \dots + H_{d-1}(t)$.

    Otherwise, if $I_2 \setminus I_1$ contains at least $d+1$ boxes in the second row, then the shape of $I_2$ is given by $(j,j)$ for some $j \ge d$. In this case, the requirement that $\overline I$ is canonical imposes no additional restriction on $I_3$, other than $I_3 \setminus I_2$ must have a unique maximum element. Such canonical chains starting from $I_2$ and finishing with $I_\ell$ are counted by the coefficient $c_{0,d+i-j}$, which is the coefficient of $t^i$ in the generating function $t^jC_0(t)$. By summing over all $j \ge 1$, we obtain the following relation
    \begin{equation}\label{eq: Hd rec}
        H_d(t) = \sum_{d'=0}^{d-1} H_{d'}(t) + \sum_{j \ge 1}t^j C_0(t) + 1 = \sum_{d'=0}^{d-1} H_{d'}(t) + \frac{t}{1-t}C_0(t) + 1.
    \end{equation}
    Importantly the ``$+1$'' in the formula above comes from the unique canonical chain with $\ell = 1$, for which the increase in the number of boxes in the first row is zero, hence it is the coefficient of $t^0$.
    
    By setting $d = 0$, we obtain
    \begin{equation}\label{eq: H0 G0 relation}
        H_0(t) = \frac{t}{1-t}C_0(t) + 1.
    \end{equation}
    And by \eqref{eq: Hd rec}, the right-most part of the equation does not depend on $d$ so
    \[
    H_d(t) - H_{d-1}(t) = \sum_{d'=0}^{d-1} H_{d'}(t) - \sum_{d'=0}^{d-2} H_{d'}(t) = H_{d-1}(t).
    \]
    Thus $H_d(t) = 2^dH_0(t)$.
    
    For the next recursion, observe that every canonical chain $I_1 \subsetneq I_2 \subsetneq \dots \subsetneq I_\ell$ counted by $c_{d,i}$ begins with (possibly zero) moves that add boxes in only the first row. Explicitly, assume that for some index $i \ge 1$ we have that $I_i$ has shape $(d+m,0)$ for some $m \ge 0$ and that $I_{i+1} \setminus I_i$ contains boxes in the second row. 
    Let us count the number of initial segments, i.e., chains that start with $I_1$ and end with $I_i$. 
    There are $2^{m-1}$ possible chains from $I_1$ to $I_i$ when $m > 0$ and just one if $m = 0$.
    The generating function for the canonical chains starting with the shape $(d+m,0)$ and whose first move adds at least one box in the second row is $H_{d+m}(t)$.
    Thus,
    \[\begin{aligned}
        C_d(t) &= H_d(t) + \sum_{m \ge 1} 2^{m-1} t^m H_{d+m}(t)
            = 2^dH_0(t) + \sum_{m \geq 1} 2^{m-1}t^m2^mH_0(t) \\
            &= 2^dH_0(t)\left(1 + \frac{1}{2}\sum_{m \geq 1} (4t)^m\right)
            = 2^dH_0(t)\left(1 + \frac{2t}{1-4t}\right).
    \end{aligned}\]
    Our goal is to compute $A(t)$ using $C_0(t)$, thus by setting $d = 0$ and applying \eqref{eq: H0 G0 relation}, we obtain
    \[
        C_0(t) = \left(\frac{t}{1-t}C_0(t) + 1\right)\left(1 + \frac{2t}{1-4t}\right).
    \]
    Solving for $C_0(t)$ yields
    \[
        C_0(t) = \frac{(1-t)(1-2t)}{1-6t+6t^2}.
    \]
    Therefore, 
    \[
        A(t) = C_0(t)/(1-t) = \frac{1-2t}{1-6t+6t^2}
    \]
    as desired.

    To obtain the second formula for $a_n$ from the first, note that $(3 \pm \sqrt 3) = \sqrt 3(\sqrt 3 \pm 1)$.
    Hence we may rewrite the formula as
    \[
    a_n = \frac{(\sqrt 3 + 1)^{n+1} + (\sqrt 3 - 1)^{n+1}}{2} (\sqrt{3})^{n-1}
    = \sum_{k = 0}^{\lfloor \frac{n+1}{2} \rfloor} (\sqrt 3)^{n+1 - 2k} \binom{n+1}{2k} (\sqrt 3)^{n-1}
    = \sum_{k = 0}^{\lfloor \frac{n+1}{2} \rfloor} 3^{n-k} \binom{n+1}{2k}.
    \]
    This last formula is clearly an integer and gives an alternative formula for $a_n$.
\end{proof}

\begin{rmk}
    The formula in Theorem~\ref{thm: Pn x P2} is known \cite[Sequence A086405]{OEIS} to also enumerate the number of nonisomorphic posets $\Pi_n$ satisfying the following properties:
    \begin{itemize}
        \item $\Pi_n$ has a unique minimum element $\hat 0$.
        \item $\Pi_n$ is graded of rank $n+1$ in the sense that, for every $p \in \Pi_n$, every maximal chain from $\hat 0$ to $p$ has the same length. 
        Note that this is distinct from requiring every maximal chain to have the same length.
        \item $\Pi_n$ has exactly two elements of each rank above $\hat 0$.
    \end{itemize}
    A direct bijection between vertices of $Q_{\tau(n)}$ and $\Pi_n$ is currently unknown.
\end{rmk}

\section{Acknowledgements}

The second author was supported in part by the Colgate University Research Council.

\section{Declaration of AI use}

No AI was used in exploration, brainstorming, coding, computation, mathematical reasoning, proving, writing, figure generation, proofreading, or any other aspect  of this work.

\bibliographystyle{plain}
\bibliography{refs}

@misc{AthanasiadisChapoton,
AUTHOR = {Christos A. Athanasiadis and Fr\'ed\'eric Chapoton},
TITLE = {Polytopes and posets associated to preorders},
NOTE = {https://arxiv.org/abs/2605.26916},
}

@article {BaldoniVergne,
    AUTHOR = {Baldoni, Welleda and Vergne, Mich\`ele},
     TITLE = {Kostant partitions functions and flow polytopes},
   JOURNAL = {Transform. Groups},
  FJOURNAL = {Transformation Groups},
    VOLUME = {13},
      YEAR = {2008},
    NUMBER = {3-4},
     PAGES = {447--469},
      ISSN = {1083-4362,1531-586X},
   MRCLASS = {52B12 (05A17 11D45 52C35)},
  MRNUMBER = {2452600},
MRREVIEWER = {Jes\'us\ A.\ De Loera},
       DOI = {10.1007/s00031-008-9019-8},
       URL = {https://doi.org/10.1007/s00031-008-9019-8},
}

@article {Chapoton,
    AUTHOR = {Chapoton, Fr\'ed\'eric},
     TITLE = {On posets and polytopes attached to arbors},
   JOURNAL = {Math. Scand.},
  FJOURNAL = {Mathematica Scandinavica},
    VOLUME = {131},
      YEAR = {2025},
    NUMBER = {3},
     PAGES = {401--449},
      ISSN = {0025-5521,1903-1807},
   MRCLASS = {52B20 (05C05 06A07)},
  MRNUMBER = {4982886},
       DOI = {10.7146/math.scand.a-159563},
       URL = {https://doi.org/10.7146/math.scand.a-159563},
}

@article {DuganEtAl,
    AUTHOR = {Dugan, William T. and Hegarty, Maura and Morales, Alejandro H.
              and Raymond, Annie},
     TITLE = {Volume and lattice points of generalized {P}itman-{S}tanley
              flow polytopes},
   JOURNAL = {S\'em. Lothar. Combin.},
  FJOURNAL = {S\'eminaire Lotharingien de Combinatoire},
    VOLUME = {93B},
      YEAR = {2025},
     PAGES = {Art. 94, 12},
      ISSN = {1286-4889},
   MRCLASS = {52B20 (05E10)},
  MRNUMBER = {4973252},
}

@article {Hille,
    AUTHOR = {Hille, Lutz},
     TITLE = {Quivers, cones and polytopes},
      NOTE = {Special issue on linear algebra methods in representation
              theory},
   JOURNAL = {Linear Algebra Appl.},
  FJOURNAL = {Linear Algebra and its Applications},
    VOLUME = {365},
      YEAR = {2003},
     PAGES = {215--237},
      ISSN = {0024-3795,1873-1856},
   MRCLASS = {16G10 (14M25 52B12)},
  MRNUMBER = {1987339},
       DOI = {10.1016/S0024-3795(02)00406-8},
       URL = {https://doi.org/10.1016/S0024-3795(02)00406-8},
}

@misc{Luo,
AUTHOR = {Congyi Luo},
TITLE = {A proof of the {A}thanasiadis-{C}hapoton ordinal-sum conjecture},
NOTE = {https://arxiv.org/abs/2609.28507},
}

@misc{OEIS,
    Author = {{OEIS Foundation Inc.}},
    Note = {Published electronically at \url{http://oeis.org}},
    Title = {The {O}n-{L}ine {E}ncyclopedia of {I}nteger {S}equences},
    Year = 2026}

@article {PitmanStanley,
    AUTHOR = {Stanley, Richard P. and Pitman, Jim},
     TITLE = {A polytope related to empirical distributions, plane trees,
              parking functions, and the associahedron},
   JOURNAL = {Discrete Comput. Geom.},
  FJOURNAL = {Discrete \& Computational Geometry. An International Journal
              of Mathematics and Computer Science},
    VOLUME = {27},
      YEAR = {2002},
    NUMBER = {4},
     PAGES = {603--634},
      ISSN = {0179-5376,1432-0444},
   MRCLASS = {52B11 (05A15 60C05)},
  MRNUMBER = {1902680},
MRREVIEWER = {Igor\ Rivin},
       DOI = {10.1007/s00454-002-2776-6},
       URL = {https://doi.org/10.1007/s00454-002-2776-6},
}

@book {Wilf,
    AUTHOR = {Wilf, Herbert S.},
     TITLE = {generatingfunctionology},
   EDITION = {Second},
 PUBLISHER = {Academic Press, Inc., Boston, MA},
      YEAR = {1994},
     PAGES = {x+228},
      ISBN = {0-12-751956-4},
   MRCLASS = {05A15 (05-02)},
  MRNUMBER = {1277813},
}

@article {DoublePosetPolytopes,
    AUTHOR = {Chappell, Thomas and Friedl, Tobias and Sanyal, Raman},
     TITLE = {Two double poset polytopes},
   JOURNAL = {SIAM J. Discrete Math.},
  FJOURNAL = {SIAM Journal on Discrete Mathematics},
    VOLUME = {31},
      YEAR = {2017},
    NUMBER = {4},
     PAGES = {2378--2413},
      ISSN = {0895-4801,1095-7146},
   MRCLASS = {52B12 (06A07 06A11 52B20)},
  MRNUMBER = {3715376},
MRREVIEWER = {Du\v sko\ Joji\'c},
       DOI = {10.1137/16M1091800},
       URL = {https://doi.org/10.1137/16M1091800},
}

@article {ReflexiveFromPosets,
    AUTHOR = {Hibi, Takayuki and Tsuchiya, Akiyoshi},
     TITLE = {Reflexive polytopes arising from partially ordered sets and
              perfect graphs},
   JOURNAL = {J. Algebraic Combin.},
  FJOURNAL = {Journal of Algebraic Combinatorics. An International Journal},
    VOLUME = {49},
      YEAR = {2019},
    NUMBER = {1},
     PAGES = {69--81},
      ISSN = {0925-9899,1572-9192},
   MRCLASS = {52B20 (13P10)},
  MRNUMBER = {3908356},
MRREVIEWER = {G\'abor\ Hetyei},
       DOI = {10.1007/s10801-018-0817-3},
       URL = {https://doi.org/10.1007/s10801-018-0817-3},
}

@article {OrderChainPolytopes,
    AUTHOR = {Hibi, Takayuki and Li, Nan and Li, Teresa Xueshan and Mu, Li
              Li and Tsuchiya, Akiyoshi},
     TITLE = {Order-chain polytopes},
   JOURNAL = {Ars Math. Contemp.},
  FJOURNAL = {Ars Mathematica Contemporanea},
    VOLUME = {16},
      YEAR = {2019},
    NUMBER = {2},
     PAGES = {299--317},
      ISSN = {1855-3966,1855-3974},
   MRCLASS = {52B20 (52B12)},
  MRNUMBER = {3963208},
MRREVIEWER = {Mizan\ R.\ Khan},
       DOI = {10.26493/1855-3974.1164.2f7},
       URL = {https://doi.org/10.26493/1855-3974.1164.2f7},
}

@article {MarkedPosetPolytopes,
    AUTHOR = {Fourier, Ghislain},
     TITLE = {Marked poset polytopes: {M}inkowski sums, indecomposables, and
              unimodular equivalence},
   JOURNAL = {J. Pure Appl. Algebra},
  FJOURNAL = {Journal of Pure and Applied Algebra},
    VOLUME = {220},
      YEAR = {2016},
    NUMBER = {2},
     PAGES = {606--620},
      ISSN = {0022-4049,1873-1376},
   MRCLASS = {06A07 (17B20 52B20)},
  MRNUMBER = {3399380},
MRREVIEWER = {Iwan\ Praton},
       DOI = {10.1016/j.jpaa.2015.07.007},
       URL = {https://doi.org/10.1016/j.jpaa.2015.07.007},
}

@article {LipschitzPolytopes,
    AUTHOR = {Sanyal, Raman and Stump, Christian},
     TITLE = {Lipschitz polytopes of posets and permutation statistics},
   JOURNAL = {J. Combin. Theory Ser. A},
  FJOURNAL = {Journal of Combinatorial Theory. Series A},
    VOLUME = {158},
      YEAR = {2018},
     PAGES = {605--620},
      ISSN = {0097-3165,1096-0899},
   MRCLASS = {06A07 (05A05 52B12)},
  MRNUMBER = {3800139},
MRREVIEWER = {Du\v sko\ Joji\'c},
       DOI = {10.1016/j.jcta.2018.04.006},
       URL = {https://doi.org/10.1016/j.jcta.2018.04.006},
}

@article {ToricBruhat,
    AUTHOR = {Lee, Eunjeong and Masuda, Mikiya and Park, Seonjeong},
     TITLE = {Toric {B}ruhat interval polytopes},
   JOURNAL = {J. Combin. Theory Ser. A},
  FJOURNAL = {Journal of Combinatorial Theory. Series A},
    VOLUME = {179},
      YEAR = {2021},
     PAGES = {Paper No. 105387, 41},
      ISSN = {0097-3165,1096-0899},
   MRCLASS = {52B05 (14M25)},
  MRNUMBER = {4190574},
MRREVIEWER = {Margherita\ Barile},
       DOI = {10.1016/j.jcta.2020.105387},
       URL = {https://doi.org/10.1016/j.jcta.2020.105387},
}

@article {StanleyTwoPosetPolytopes,
    AUTHOR = {Stanley, Richard P.},
     TITLE = {Two poset polytopes},
   JOURNAL = {Discrete Comput. Geom.},
  FJOURNAL = {Discrete \& Computational Geometry. An International Journal
              of Mathematics and Computer Science},
    VOLUME = {1},
      YEAR = {1986},
    NUMBER = {1},
     PAGES = {9--23},
      ISSN = {0179-5376,1432-0444},
   MRCLASS = {52A25 (52A40)},
  MRNUMBER = {824105},
MRREVIEWER = {P.\ McMullen},
       DOI = {10.1007/BF02187680},
       URL = {https://doi.org/10.1007/BF02187680},
}

@incollection {WachsPosetTopology,
    AUTHOR = {Wachs, Michelle L.},
     TITLE = {Poset topology: tools and applications},
 BOOKTITLE = {Geometric combinatorics},
    SERIES = {IAS/Park City Math. Ser.},
    VOLUME = {13},
     PAGES = {497--615},
 PUBLISHER = {Amer. Math. Soc., Providence, RI},
      YEAR = {2007},
      ISBN = {978-0-8218-3736-8; 0-8218-3736-2},
   MRCLASS = {06B30 (05E10 52C35 55R80)},
  MRNUMBER = {2383132},
       DOI = {10.1090/pcms/013/09},
       URL = {https://doi.org/10.1090/pcms/013/09},
}

@article {Postnikov,
    AUTHOR = {Postnikov, Alexander},
     TITLE = {Permutohedra, associahedra, and beyond},
   JOURNAL = {Int. Math. Res. Not. IMRN},
  FJOURNAL = {International Mathematics Research Notices. IMRN},
      YEAR = {2009},
    NUMBER = {6},
     PAGES = {1026--1106},
      ISSN = {1073-7928,1687-0247},
   MRCLASS = {05E30},
  MRNUMBER = {2487491},
       DOI = {10.1093/imrn/rnn153},
       URL = {https://doi.org/10.1093/imrn/rnn153},
    volume = {2009}
}

@misc{PreorderSupportEnumerators,
AUTHOR = {Yueming Zhong},
TITLE = {Support enumerators of two-row grids and comb posets},
NOTE = {https://arxiv.org/abs/2611.11259},
}

\end{document}